\documentclass[12pt]{article}
\usepackage[utf8]{inputenc}
\usepackage{amssymb,bm,graphicx,xcolor,tipa,tikz}
\usepackage{mathtools}
\usepackage{amsthm}
\usetikzlibrary{decorations.pathreplacing, arrows.meta}
\usepackage[T1]{fontenc}
\usepackage[hidelinks]{hyperref}

\newtheorem{thm}{Theorem}[section]

\newtheorem{conj}[thm]{Conjecture}

\newtheorem*{cor*}{Corollary}
\newtheorem{lem}[thm]{Lemma} 
\newtheorem{fact}[thm]{Fact}
\newtheorem{prop}[thm]{Proposition}

\theoremstyle{definition}

\theoremstyle{remark}

\newtheorem*{rek*}{Remark}

\newtheorem*{cla*}{Claim}

\renewcommand{\b}{\bm{2}}
\newcommand{\Z}{\mathbb{Z}}

\newcommand{\R}{\mathbb{R}}

\renewcommand{\-}{\setminus}

\newcommand{\bp}{\begin{proof}}
\newcommand{\ep}{\end{proof}}

\newcommand{\eqn}[1]{\begin{align}#1\end{align}}

\renewcommand{\phi}{\varphi}

\renewcommand{\|}{\Vert}
\DeclarePairedDelimiter\ceil{\lceil}{\rceil}
\DeclarePairedDelimiter\floor{\lfloor}{\rfloor}
\title{Reflections and lonely runners}
\author{Fei Peng\thanks{Georgia Institute of Technology, Atlanta, GA 30332. Email: \texttt{ff@gat}\texttt{ech.edu}.}} 
\date{December 21, 2026}

\begin{document}

\maketitle

\begin{abstract}
We prove the lonely runner conjecture for $n$ distinct positive integer speeds up to $(2+\epsilon)n$, whenever $n\ge n_0$. Here $\epsilon>0$ and $n_0$ are absolute constants. In this range, we show that every counterexample or tight instance is obtained from $[n]$ by doubling some of its elements.
As an application, we show that in every tight instance other than $[n]$, the fastest speed is at least $2n-(2+o(1))\log n$. The coefficient $2$ is best possible.

\end{abstract}

\section{Introduction}
Consider a circle of circumference~$1$. One runner stands at the origin, and~$n$ other runners start there with distinct positive integer speeds $v_1,\dots,v_n$. Write $\|x\|=\min_{m\in\Z}|x-m|$ for the distance from $x$ to the nearest integer. At time $t$, the distance of runner $i$ from the origin is $\|tv_i\|$. The lonely runner conjecture asserts that there is a time at which all these distances are at least~$1/(n+1)$.
Our main result concerns sets of speeds bounded by a little more than $2n$.

\begin{thm}\label{main}
    There exist absolute constants $\epsilon>0$ and $n_0$ such that, if~$n\ge n_0$ and $1\le v_1<\dots<v_n\le (2+\epsilon)n$ are integers, there is a real~$t$ with~$\|tv_i\|\ge 1/(n+1)$ for every $i$.
\end{thm}

\subsection{Previous work}

Tao~\cite[Proposition~1.6]{Tao} proved the conjecture when all speeds are at most~$1.2n$, and asked whether $1.2n$ can be replaced by $2n$. 
Bohman and the author~\cite{BP} used coprime mappings to extend this range, for sufficiently large~$n$, to $2n-\exp(C(\log\log n)^2)$. Pomerance~\cite{Pom} improved the bound for these mappings, extending the speed range to $2n-C'(\log n)^2$. Here~$C,C'>0$ are absolute constants. 

The conjecture was posed by Wills~\cite{Wills67} in terms of Diophantine approximation. Cusick~\cite{Cusick73} later gave an equivalent formulation in terms of view obstruction by cubes. The formulation with runners is due to Goddyn and first appeared in the work of Bienia, Goddyn, Gvozdjak, Seb\H{o} and Tarsi~\cite{BGGST98}. The original conjecture allows distinct real speeds. It suffices to consider integer speeds~\cite[Section~4]{BHK01}. Perarnau and Serra~\cite{PS25} survey the problem.

A few recent results on unrestricted speeds concern the \textit{maximum loneliness}
\[\mathrm{ML}(V)=\max_{t\in\R}\ \min_{v\in V}\|tv\|\]
of a finite set $V$ of positive integers, a notation introduced by Kravitz~\cite{Kravitz21}.
The conjecture states that $\mathrm{ML}(V)\ge1/(n+1)$ for every set~$V$ of~$n$ positive integers. 
Bedert~\cite{Bedert25} proved $\mathrm{ML}(V)\ge 1/(2n)+n^{-5/3-o(1)}$ for large $n$. Hu and Jing~\cite{HJ26} proved that there is an absolute $c>0$ such that~$\mathrm{ML}(V)>(1+c)/(2n)$ for every $n\ge2$. Subsequent work~\cite{Uyar26,Ren26,Lu26,Dubats26,SilverBounds26} has led to the bounds $\mathrm{ML}(V)>0.5275/n$ for every $n\ge2$ and~$\mathrm{ML}(V)>0.561/n$ for all sufficiently large $n$.

There has also been progress for small numbers of runners. Rosenfeld~\cite{Rosenfeld8} proved the conjecture for eight runners, and subsequent work covers up to fifteen runners, that is,~$n\le14$ in our notation~\cite{Trak26,ST26,Allikvere26}.

Theorem~\ref{main} is also proved by Wu and Q.~Peng~\cite{WP26} and by Dumitru and Nacu~\cite{DN26} in work concurrent with the first version of this paper. Wu and Peng give explicit constants, while Dumitru and Nacu prove a more general stability result using a compactness argument. Ren~\cite{Ren26} subsequently announced a proof for all~$n$ with speeds up to $2.00005(n+1)$. Our proof is elementary.

\subsection{Tight instances}\label{sec:tight}

\begin{figure}[ht]
\centering
\begin{tikzpicture}[x=0.67cm,y=0.59cm]
  \node[anchor=east] at (0,2) {$[7]$};
  \node[anchor=east] at (0,1) {$2[7]$};
  \node[anchor=east] at (0,0) {$([7]\setminus\{6\})\cup\{12\}$};
  \foreach \j in {1,...,14}{
    \node[font=\small] at (\j,-0.78) {\j};
    \draw[fill=white] (\j,2) circle (2.3pt);
    \draw[fill=white] (\j,1) circle (2.3pt);
    \draw[fill=white] (\j,0) circle (2.3pt);
  }
  \foreach \j in {1,...,7} {\fill (\j,2) circle (2.3pt);}
  \foreach \j in {2,4,...,14} {\fill (\j,1) circle (2.3pt);}
  \foreach \j in {1,2,3,4,5,7,12} {\fill (\j,0) circle (2.3pt);}
\end{tikzpicture}
\caption{Three tight instances: $[7]$, $2[7]$ and $([7]\setminus\{6\})\cup\{12\}$. A filled circle is a speed and an open circle is an integer that is not a speed.}\label{fig:models}
\end{figure}
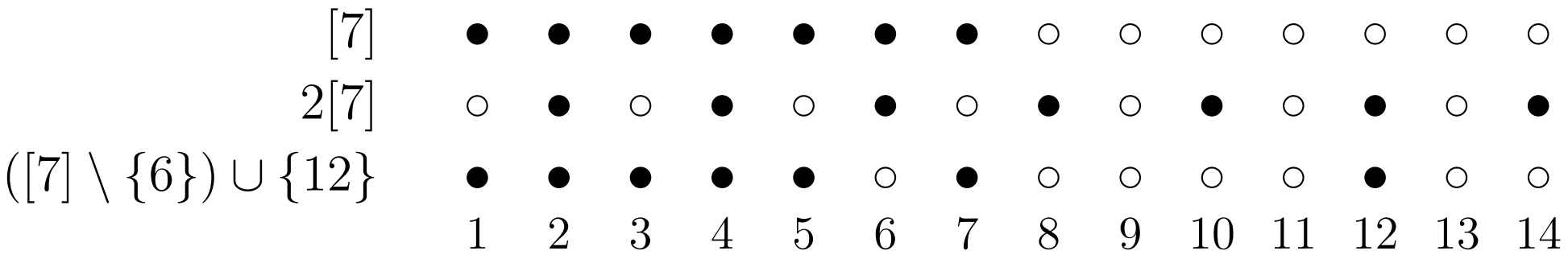

The bound $1/(n+1)$ in the conjecture cannot be improved. We call a set~$V$ of $n$ positive integers \textit{tight} if $\mathrm{ML}(V)=1/(n+1)$. The simplest example is~$[n]=\{1,\dots,n\}$; see for instance~\cite{Kravitz21}. 
Multiplying all speeds by a positive integer $k$ does not change the maximum loneliness, so $k[n]$ is also tight.
Goddyn and Wong~\cite{GW06} found tight instances not of the form $k[n]$. Figure~\ref{fig:models} illustrates a few examples.

Observe that all three instances in Figure~\ref{fig:models} can be obtained from~$[7]$ by doubling some of its elements. Doubling none gives~$[7]$, doubling all gives~$2[7]$, and doubling just~$6$ gives~$([7]\-\{6\})\cup\{12\}$. We will show that, in the speed range of Theorem~\ref{main}, every tight instance can be obtained in this way from~$[n]$.

In fact, our structural theorem will simultaneously handle tight instances and potential counterexamples. We call a time $t$ a \textit{loose witness} of $V$ if~$\|tv_i\| > 1/(n+1)$ for every $v_i$. 
Thus,~$V$ has no loose witness precisely when $\mathrm{ML}(V)\le1/(n+1)$; that is, when $V$ is tight or is a counterexample to the conjecture. 

\begin{thm}\label{exact}
    For some $\epsilon >0$ and all sufficiently large $n$, if $v_n\le (2+\epsilon)n$ and~$V$ has no loose witness, then either $V=2[n]$ or \eqn{\label{doubled}V=([n]\-R)\cup 2R,\qquad\text{ for some }R\subseteq [n]\cap(2n/3,n].}
\end{thm}

Theorem~\ref{main} follows easily from this. 
\bp[Proof of Theorem~\ref{main}, assuming Theorem~\ref{exact}]
If $V$ has a loose witness, we are done. Otherwise, Theorem~\ref{exact} gives two possibilities. The first case $2[n]$ is tight, so it is not a counterexample. For a speed set of the form~\eqref{doubled}, note that $t=1/(n+1)$ works, since no multiple of $n+1$ can lie in $V$.
\ep

We can also apply Theorem~\ref{exact} to the study of small tight instances. Let \[M_n=\min\{\max V:V\text{ is tight and }V\neq[n]\}.\] This measures how small the fastest speed can be in a tight instance, excluding $[n]$. For example, $M_7=12$~\cite[p.~2]{GW06}, attained by the last instance in Figure~\ref{fig:models}. The construction of Goddyn and Wong~\cite[p.~10]{GW06}, together with the prime number theorem, gives $M_n\le 2n-(2-o(1))\log n$ for infinitely many~$n$. On the other hand,~\cite{Pom} implies that $M_n\ge 2n-O(\log^2n)$. Perarnau and Serra~\cite{PS25} write that ``bridging the gap would require new ideas on the Jacobsthal problem''. We close this gap.
\begin{thm}\label{gap}
    We have $M_n\ge 2n-(2+o(1))\log n$ as $n\to\infty$. Together with~\cite{GW06}, this gives
\[\limsup_{n\to\infty} \frac{2n-M_n}{\log n} = 2.\]
\end{thm}
Curiously, our proof bypasses the Jacobsthal problem altogether.

\subsection{Looking for loose witnesses}\label{sec:witness}

Fix $\epsilon>0$, to be chosen later, and a set of speeds $V=\{v_1,\dots,v_n\}$ with~$1\le v_1<\dots<v_n\le(2+\epsilon)n$. Write \[A=n+1,\qquad B=\max\{2A,v_n\}\le (2+\epsilon)A.\] 

Almost all loose witnesses in this paper have the following special form. Let~$Q\ge 2$ and let $u$ be an integer coprime to $Q$. We write \[t_Q(u)=\frac aQ,\] where $a\in[Q-1]$ is an integer satisfying $au\equiv 1\pmod Q$.

\begin{fact}\label{modular}
    Let $Q\ge 2$, let $u$ be coprime to $Q$ and let $k\in\Z^+$. If an integer $v$ is not congruent to any of $0,\pm u,\pm 2u,\dots,\pm(k-1)u$ modulo~$Q$, then~$\|t_Q(u)\,v\|\ge k/Q$. In particular, if no speed is congruent to any of these classes and $Q< kA$, then $t_Q(u)$ is a loose witness.
\end{fact}
\bp
Write $v\equiv ju\pmod Q$ with $0\le j<Q$. Then $av\equiv j\pmod Q$, so~$\|t_Q(u)\,v\|=\|j/Q\|=\min\{j,Q-j\}/Q$. By assumption, neither $j$ nor~$Q-j$ lies in $\{0,1,\dots,k-1\}$.
\ep

As a toy example, take $u=k=1$ in Fact~\ref{modular}: if $2\le Q< A$ and no speed is a multiple of $Q$, then $t_Q(1)=1/Q$ is a loose witness.

We will apply Fact~\ref{modular} in many specific situations. The next lemma combines two of them into one statement. We call an integer in $[B]$ that is not a speed a \textit{hole}, and call a pair $(H,T)$ of positive integers \textit{hole-sum} if~$H$,~$T$ and $H+T$ are all holes. For example, $(H,H)$ is hole-sum if and only if $H$ and $2H$ are holes.

\begin{lem}\label{rules}
    Suppose $V$ has no loose witness. If $(H,T)$ is hole-sum, $H$ and~$T$ are coprime or equal, and $H+T<2A$, then $H+T+\min\{H,T\}\le B$.
\end{lem}

\bp
Suppose $H+T+\min\{H,T\}>B$. If $H$ is equal to $T$, we have~$H< A$ and $3H>B$, so the multiples of $H$ in $[B]$ are $H$ and $2H$. Both are holes, so~$t_H(1)=1/H$ is a loose witness by Fact~\ref{modular}, a contradiction.

Otherwise $H$ and $T$ are coprime. Let $q=H+T$. Then $q<2A$, and~$H$ is coprime to $q$ because it is coprime to~$T$. The only integers in $[B]$ congruent to~$0$ or $\pm H$ modulo~$q$ are $H$, $T$ and $q$, which are holes. By Fact~\ref{modular} with~$k=2$,~$t_q(H)$ is a loose witness, a contradiction.
\ep

\subsection{Overview of the paper}\label{subsec:overview}

\begin{figure}[ht]
\centering
\begin{tikzpicture}[x=0.7cm,y=0.6cm]
  \node[anchor=east] at (0.2,0) {$[7]$};
  \foreach \a in {1,...,8}{
    \pgfmathsetmacro{\hh}{0.35+0.15*(17-2*\a)}
    \ifnum\a=8
      \draw[dashed, red] (\a,0.18) .. controls (\a,\hh) and (17-\a,\hh) .. (17-\a,0.18);
    \else
      \draw (\a,0.18) .. controls (\a,\hh) and (17-\a,\hh) .. (17-\a,0.18);
    \fi
  }
  \foreach \j in {1,...,16}{\draw[fill=white] (\j,0) circle (2.3pt);}
  \foreach \j in {1,...,7}{\fill (\j,0) circle (2.3pt);}
  \foreach \j in {1,...,16}{\node[font=\small] at (\j,-0.6) {\j};}
  \begin{scope}[yshift=-1.55cm]
  \node[anchor=east] at (0.2,0) {$2[7]$};
  \foreach \a in {1,...,8}{
    \pgfmathsetmacro{\hh}{-0.35-0.15*(17-2*\a)}
    \ifnum\a=1
      \draw[dashed, red] (\a,-0.18) .. controls (\a,\hh) and (17-\a,\hh) .. (17-\a,-0.18);
    \else
      \draw (\a,-0.18) .. controls (\a,\hh) and (17-\a,\hh) .. (17-\a,-0.18);
    \fi
  }
  \foreach \j in {1,...,16}{\draw[fill=white] (\j,0) circle (2.3pt);}
  \foreach \j in {2,4,...,14}{\fill (\j,0) circle (2.3pt);}
  \end{scope}
\end{tikzpicture}
\caption{Reflection $R_q$ for $n=7$, $B=16$ and $q=17$. In both sets, every pair contains exactly one speed, except for the dashed pair, which contains none.
}\label{fig:reflection}
\end{figure}
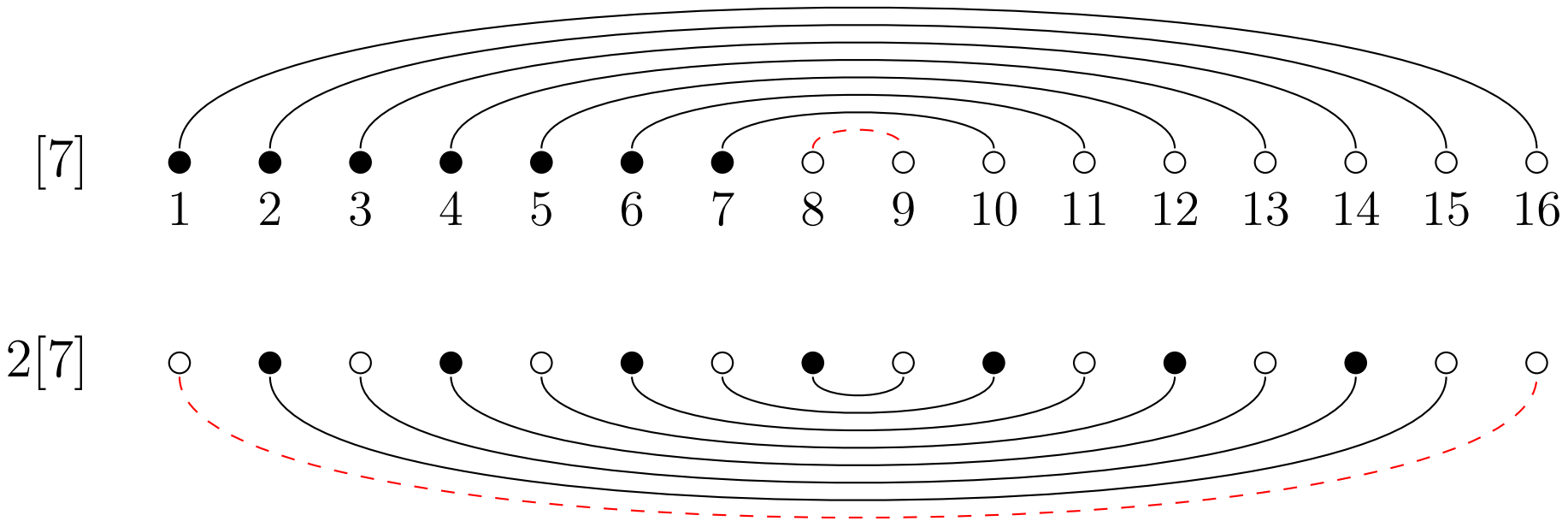

The proof of Theorem~\ref{exact} begins with the following observation, which we prove in Section~\ref{sec:reflection}. For suitable odd moduli $q$ slightly larger than $B$, the reflection about $q/2$, $R_q:a\mapsto q-a$, almost exchanges speeds and holes. Figure~\ref{fig:reflection} shows that $[n]$ and $2[n]$ have this property.

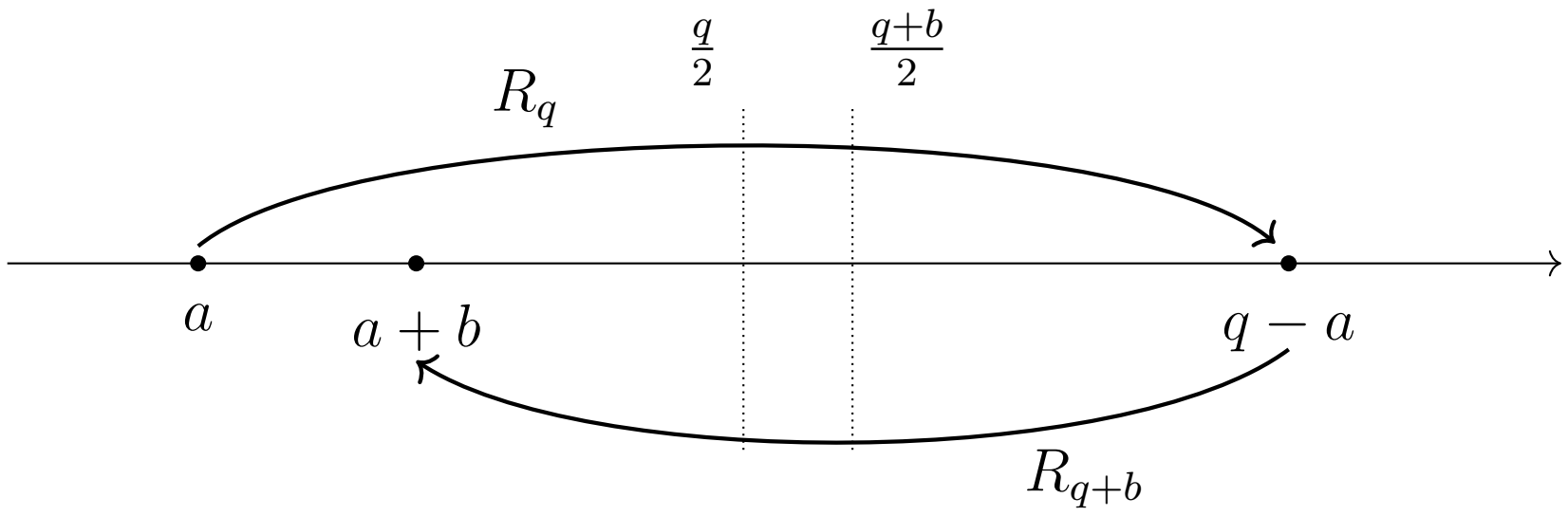
\begin{figure}[ht]
\centering
\begin{tikzpicture}[x=1.9cm,y=1cm]
  \draw[->] (0.3,0)--(6.0,0);
  \foreach \x/\l/\pos in {1.0/a/below, 1.8/a+b/below, 5.0/q-a/below}{
    \fill (\x,0) circle (1.6pt) node[\pos=4pt] {$\l$};
  }
  \foreach \x/\l in {3.0/{q/2}, 3.4/{(q+b)/2}}{
    \draw[densely dotted] (\x,-1.3)--(\x,1.1);
  }
  \node[above] at (2.85,1.1) {$\frac q2$};
  \node[above] at (3.6,1.1) {$\frac{q+b}2$};
  \draw[->,thick] (1.0,0.12) .. controls (1.6,1.05) and (4.4,1.05) .. (4.95,0.14);
  \node at (2.2,1.15) {$R_q$};
  \draw[->,thick] (5.0,-0.6) .. controls (4.4,-1.45) and (2.4,-1.45) .. (1.8,-0.68);
  \node at (4.25,-1.5) {$R_{q+b}$};
\end{tikzpicture}
\caption{Reflecting about $q/2$ and then about $(q+b)/2$ results in a translation by $b$.
}\label{fig:compose}
\end{figure}

Reflections are useful because two of them compose to a translation, namely $R_{q+b}\circ R_q(a)=a+b$,
as shown in Figure~\ref{fig:compose}.
Hence, if both $R_q$ and $R_{q+b}$ almost exchange speeds and holes, then the translation $a\mapsto a+b$ almost preserves the set of speeds. Since both moduli are odd, $b$ needs to be even.

Section~\ref{sec:reflection} proves the reflection property. In Section~\ref{sec:rows} we draw the even integers in one strip and the odd integers in another, and use the reflection property to show that small even translations almost preserve the speeds. 
Section~\ref{sec:classify} uses them to find a cut in each strip, with almost all its speeds before the cut and almost all its holes after it. The equality case of Lemma~\ref{rules} then shows that $V$ must be close to either $[n]$ or $2[n]$. 

In Section~\ref{sec:endgame}, we treat these two cases separately. We show that in the first case $V$ must have the form~\eqref{doubled}, whereas in the second case~$V$ must be~$2[n]$ itself. This completes the proof of Theorem~\ref{exact} and hence Theorem~\ref{main}. Finally, Section~\ref{loggap} uses Theorem~\ref{exact} to prove Theorem~\ref{gap}.

\section{Reflection across a modulus}\label{sec:reflection}

Throughout the paper, let $p$ denote a prime. For a positive integer $m$, call a residue modulo~$m$ a \textit{unit} if it is coprime to $m$, and write $\beta(m)$ for the proportion of nonunits among the $m$ residues. A residue is a nonunit exactly when some prime factor of~$m$ divides it, and each prime factor~$p$ of~$m$ divides a~$1/p$ proportion of the residues. Hence~$\beta(m)\ge1/p$ for each such~$p$, and
\[
  \beta(m)\le\sum_{p\mid m}\frac1p.
\] 

The goal of this section is to show that for suitable integers $q$, almost every pair $\{a,q-a\}$ contains exactly one speed.
Roughly speaking, we look for integers just above $B$ that are prime-like, so our condition on $q$ is
\begin{equation}\label{qcond}
  B<q\le (2+\alpha)A,\qquad \beta(q)\le\alpha.
\end{equation}
We will always take $\alpha<1/2$. Then every $q$ satisfying~\eqref{qcond} is odd.

View $V$ as a subset of $\Z/q\Z$ and write $\Lambda$ for its complement, including zero. The sets $X=\Lambda\cap(-\Lambda)$ and $Y=V\cap(-V)$ record where the two members of a pair $a, q-a$ are both absent or both present. We will show that $X$ and $Y$ are small when $\alpha$ is small.

\begin{lem}\label{reflection}
    For every $\delta >0$ there is $\alpha>0$ with the following property for all sufficiently large $A$. If $V$ has no loose witness and $q$ satisfies~\eqref{qcond}, then~$|X|+|Y|\le \delta A$.
\end{lem}

The proof of Lemma~\ref{reflection} occupies the rest of the section. We first prove a counting lemma that we will also use in later sections.

\subsection{Nonunits in arithmetic progressions}\label{sec:progressions}

We will show that the terms of a long arithmetic progression avoiding all small prime factors have few nonunits on average.

\begin{lem}\label{avgtotient}
    Let $K\ge1$ be an integer and let $c>0$, and suppose $A$ is sufficiently large in terms of $K$ and $c$. Let $\mathcal P$ be an arithmetic progression of $N\ge cA$ positive integers less than $3A$, whose common difference has no prime factor greater than $K$ and whose terms are all coprime to $K!$. Then
    \[
      \frac1N\sum_{d\in\mathcal P}\beta(d)\le\frac1K.
    \]
\end{lem}
\bp
We may assume $K\ge2$. Each term $d$ is coprime to $K!$, so every prime factor of $d$ lies in $(K,3A)$. Summing $\beta(d)\le\sum_{p\mid d}1/p$ over $d\in\mathcal P$ and exchanging the order of summation, we get
\[
 \sum_{d\in\mathcal P}\beta(d)\le\sum_{K<p<3A}\frac{|\mathcal P\cap p\Z|}p.
\]
Since every $p>K$ is odd and does not divide the common difference,~$|\mathcal P\cap p\Z|\le N/p+1$ and 
\begin{equation}\label{primesum}
 \sum_{p>K}\frac1{p^2}
 \le\sum_{\substack{m>K\\m\ \text{odd}}}\frac1{m^2}
 \le\frac12\sum_{\substack{m>K\\m\ \text{odd}}}
     \left(\frac1{m-1}-\frac1{m+1}\right)
 \le\frac1{2K}.
\end{equation}
Hence
\[
 \frac1N\sum_{d\in\mathcal P}\beta(d)\le\sum_{p>K}\frac1{p^2}+\frac1N\sum_{m=1}^{3A}\frac1m\le\frac1{2K}+\frac{1+\log(3A)}{cA},
\]
which is at most $1/K$ for large $A$.
\ep

\subsection{Holes just below \texorpdfstring{$2A$}{2A}}

Let $2X=\{2\lambda:\lambda\in X\}$. The first step is to show that few elements of $Y$ lie outside $2X$.

\begin{lem}\label{2xy}
    Let $\alpha\in(0,1/10]$ and let $q$ satisfy~\eqref{qcond}. If~$V$ has no loose witness, then $|Y\-2X|\le 10\alpha A$.
\end{lem}
\bp
We first prove that $|2X\-Y|$ is small. Consider $\lambda\in X$ coprime to $q$.
If no speed is congruent to $\pm2\lambda$ modulo~$q$, then Fact~\ref{modular} with~$k=3$ shows that $t_q(\lambda)$ is a loose witness, since $q\le2.1A<3A$. This contradicts the assumption.

Suppose that exactly one speed, $v$, is congruent to $\pm 2\lambda\pmod q$. At time $t_q(\lambda)$, the runner with speed $v$ is at distance $2/q$ from the origin, and by Fact~\ref{modular} with~$k=3$, every other runner is at distance at least $3/q$. 

Assume for the sake of contradiction that $v>3\alpha A$. 
Shift~$t_q(\lambda)$ by $1/(3Aq)$ in the direction that moves $v$ farther from the origin. Every other runner moves by at most $B/(3Aq)<0.7/q$, so they all remain at distance at least~$2.3/q > 1/A$ from the origin. The runner with speed $v$ is now at distance \[\frac2q+\frac v{3Aq}>\frac{2+\alpha}q\ge\frac1A.\] The shifted time is then a loose witness, a contradiction. It follows that~$v\le 3\alpha A$. Each such speed accounts for at most two residues in~$2X\-Y$. The nonunits contribute at most $\alpha q$ more. Hence $2X\-Y$ has at most $6\alpha A+\alpha q<10\alpha A$ elements.

Finally, note that $|X|=q-|V\cup(-V)|=q-(2n-|Y|)>|Y|$. Hence~$|Y\-2X|\le|2X\-Y|$.
\ep

Call an integer step $1\le z<A/10$ \textit{exceptional} if the three terms
\[q-z,\quad q-2z,\quad q-4z\]
are all speeds. We will show that few steps are exceptional.

\begin{lem}\label{fewexceptional}
    Let $\alpha$ and $q$ be as in Lemma~\ref{2xy}, and set
    $E=Y\-2X$. If~$V$ has no loose witness, then every exceptional step $z$
    has $2z\in E$ or $4z\in E$. In particular, there are at most
    $2|E|$ exceptional steps.
\end{lem}
\bp
First observe that at least one of $2z$ and $4z$ is a speed. Otherwise, let $Q$ be the integer in $(B+4z,B+6z]$ congruent to $1$ modulo~$2z$. Then~$\gcd(Q,2z)=1$, and $Q\le B+6z<2.7A$ since $B<q\le2.1A$ and~$z<A/10$. Since $Q-4z>B$, the only integers in $[B]$ congruent to~$0,\pm2z,\pm4z$ modulo~$Q$ are $2z$ and $4z$, which are holes. By Fact~\ref{modular} with~$k=3$,~$t_Q(2z)$ is a loose witness, a contradiction.

Choose a speed $u\in\{2z,4z\}$. Since $z$ is exceptional, both $q-u$ and~$q-u/2$ are speeds. The first gives $u\in Y$, and the second gives $u\notin2X$. Thus,~$u\in E$.
\ep

Whenever a step $z$ is not exceptional, at least one of $q-z,q-2z,q-4z$ is missing from $V$. 
We will choose $x$ so that none of the steps~$x,2x,\dots,Lx$ is exceptional. At each step, we also want a missing integer with few nonunits.

\begin{lem}\label{twoholes}
    Let $\sigma\in(0,1/10]$ and let $L$ be a positive integer. For sufficiently small $\alpha>0$ and sufficiently large $A$, if $V$ has no loose witness and $q$ satisfies~\eqref{qcond}, then there is a positive even integer $x$ with
    \[
       \frac{\sigma A}8<Lx\le\frac{\sigma A}4
    \]
    such that for every $j\in[L]$, at least one of
    \[
       q-jx,\qquad q-2jx,\qquad q-4jx
    \]
    is a hole $d_j<2A$ such that fewer than $x/8$ residues modulo~$d_j$ are nonunits.
\end{lem}
\bp
Choose an integer $K>4L$ large enough that $6L/K<\sigma/(128L)$, and set $M=K!$. Try the multiples $x$ of $M$ in $(\sigma A/(8L),\sigma A/(4L)]$. There are~$N=\sigma A/(8LM)+O(1)$ choices. Take $\alpha<\min\{1/K,\sigma/(8L)\}$ small enough that $20L\alpha A<N/2$ for large $A$. This is possible since $N/A$ tends to a positive constant.

Fix $j\in[L]$. Since $jx\le\sigma A/4<A/10$, Lemmas~\ref{2xy} and~\ref{fewexceptional} give at most $20\alpha A$ choices of $x$ for which $jx$ is exceptional. Discard these choices for each~$j\in[L]$. More than half the choices remain. For each remaining $x$, every triple contains an integer outside $V$. All three integers lie in $(0,2A)$ since~$q-2A\le\alpha A<x$ and $4Lx\le\sigma A$, so the missing integers are holes.

It remains to bound the proportions of nonunits. Fix $r\in\{1,2,4\}$ and~$j\in[L]$. As $x$ runs through the original $N$ choices, the integers $q-rjx$ form an arithmetic progression with common difference $rjM$. Since $\beta(q)\le\alpha$ and~$\alpha<1/K$, no prime $p\le K$ divides $q$. Thus, each term is coprime to $M$. Also~$rj\le4L<K$, so Lemma~\ref{avgtotient} applies to each of these $3L$ progressions.

It follows that the average of
\[
  \sum_{j=1}^L\sum_{r\in\{1,2,4\}}\beta(q-rjx)
\]
over the original choices is at most $3L/K$. Since the terms are nonnegative and more than half the choices remain, the average over the remaining choices is at most $6L/K$. Choose an $x$ for which the sum is at most this average. For each $j$, choose a hole $d_j$ from the corresponding triple. Then
\[
          d_j\beta(d_j)\le d_j\frac{6L}K
          <2A\cdot\frac{\sigma}{128L}<\frac x8.\qedhere
\]
\ep

\subsection{Proof of Lemma~\ref{reflection}}

Our plan is to remove a few elements from $X$ so that, for each $j\in[L]$, at least one of the differences $jx,2jx,4jx$ cannot occur among the remaining elements. We will then use the pigeonhole principle to bound $|X|$.

\begin{figure}[ht]
\centering
\begin{tikzpicture}[x=0.5cm,y=0.5cm,>={Stealth[length=1.6mm]}]
  \foreach \a in {0,...,9} \foreach \b in {0,...,7} \fill[black!25] (\a,\b) circle (0.7pt);
  \foreach \a in {0,...,9} \node[font=\scriptsize] at (\a,-0.75) {\a};
  \foreach \b in {0,...,7} \node[font=\scriptsize] at (-0.8,\b) {\b};
  \foreach \a in {0,1,4,5} \foreach \b in {0,1,4,5}{
    \fill (\a,\b) circle (2.6pt);
    \draw[red!75!black,thick] (\a+2,\b+1) circle (2.6pt);
    \fill[blue!70!black] (\a+4,\b+2) +(-2.4pt,-2.4pt) rectangle +(2.4pt,2.4pt);
  }
  \draw[->,thick] (0.24,0.12) -- (1.76,0.88);
  \draw[->,thick] (2.24,1.12) -- (3.76,1.88);
\end{tikzpicture}
\caption{The dots show $D^2$, where $D=\{0,1,4,5\}$. Shifting by $(2,1)$ takes dots to circles and circles to squares. Since no two elements of $D$ differ by~$2$, consecutive copies share no column, and the first and last share no row.
Thus, they are all disjoint.}\label{fig:translates}
\end{figure}
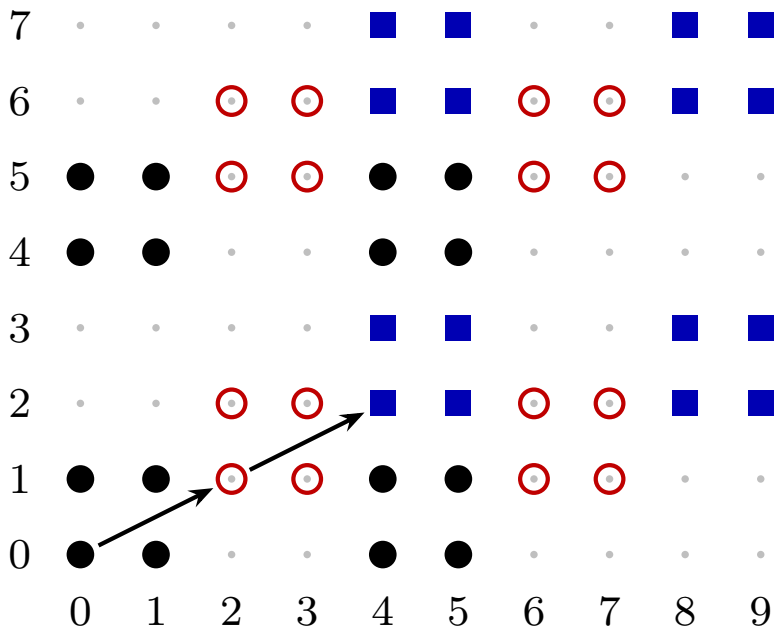

\bp
We may assume $\delta\le1$. Let $\sigma=\delta/10$ and choose a positive integer $L$ with $(L+1)\sigma^3>27$. Choose $\alpha<\sigma$ small enough and $A$ large enough for Lemma~\ref{twoholes} to apply. Let $x$ and $d_1,\dots,d_L$ be as in that lemma and set
\[
   z_j=q-d_j\in\{jx,2jx,4jx\}.
\]

View $X$ as a subset of $\{0,\dots,q-1\}$. Keep only the elements that lie in~$(\sigma A,q-\sigma A)$ and are coprime to every $d_j$, and call the resulting set $D$. We lose at most $2\sigma A+O(1)$ elements at the two ends. Since $z_j\le4Lx\le\sigma A$, every integer in this interval lies in $[d_j-1]$. Thus, each of the $L$ coprimality conditions removes fewer than $x/8$ elements by Lemma~\ref{twoholes}. Altogether they remove fewer than $Lx/8\le\sigma A/32$ elements.

We claim that no two elements of $D$ differ by $z_j$. Suppose $H,H+z_j\in D$, and let $T=q-(H+z_j)=d_j-H$. Both $H$ and $T$ lie in $(\sigma A,q-\sigma A)$, which lies below $2A$ since $\alpha<\sigma$. Both are holes, since $H,H+z_j\in X$. As~$d_j$ is a hole, the pair $(H,T)$ is hole-sum, and $H$ and $T$ are coprime since $H$ is coprime to $d_j=H+T$. But $H+T=d_j<2A$ and
\[
  d_j+\min\{H,T\}>d_j+z_j=q>B,
\]
contradicting Lemma~\ref{rules}.

For each $j$, we have ruled out one of three differences. To test all three at once, let $D^3$ be the set of ordered triples from $D$ and consider the $L+1$ translates
\[
 D^3+i(x,2x,4x),\qquad 0\le i\le L.
\]
Figure~\ref{fig:translates} shows a two-dimensional version of this argument. Each translate lies in $[q]^3$ since every element of $D$ is below $q-\sigma A$ and $4Lx\le\sigma A$. Suppose the translates with indices $i$ and $i+j$ meet, where $j>0$. Subtracting~$i(x,2x,4x)$ from a common point gives
\[
 (a,b,c)=(a',b',c')+(jx,2jx,4jx)
\]
for two triples in $D^3$. Thus, all three differences occur in $D$, including $z_j$, a contradiction. The translates are pairwise disjoint, so
\[
 (L+1)|D|^3\le q^3<(3A)^3.
\]
By our choice of $L$, this gives $|D|<\sigma A$. Adding back the discarded elements gives $|X|<4\sigma A$ for large $A$. Since $|Y|<|X|$, $|X|+|Y|<8\sigma A<\delta A$.
\ep

\section{From reflections to two strips}\label{sec:rows}

The goal of this section and the next one is to show that a set of speeds without a loose witness must be close to one of the two configurations $[n]$ and $2[n]$ from the introduction.

\begin{prop}\label{structure}
    For every $\delta>0$ there is $\epsilon>0$ with the following property for all sufficiently large $A$. If $V$ has no loose witness and $B\le(2+\epsilon)A$, then~$|W\-V|=|V\-W|\le\delta A$ for some $W\in\{[n],2[n]\}$.
\end{prop}

Fix a tolerance $\delta$. We work with one set of speeds $V$ and will choose $\epsilon$ small enough in terms of $\delta$. For each small even $b$ we first find two moduli~$q$ and $q+b$ satisfying~\eqref{qcond}. Comparing their reflections shows that for few integers $a$, exactly one of $a$ and $a+b$ is a speed. We will then find one shift for which we can control how many holes move to speeds in terms of the length of the shift itself.

\subsection{Two moduli at a prescribed distance}

To compose two reflections we need two moduli satisfying~\eqref{qcond} at a prescribed distance $b$. A single such modulus is easy to find: for large $A$, any prime in~$(B,(2+\alpha)A]$ will do. However, requiring both $q$ and $q+2$ to be prime is the twin prime problem. Fortunately, we only need $\beta(q)$ to be small, which an averaging argument based on Lemma~\ref{avgtotient} can guarantee.

\begin{lem}\label{twomoduli}
    Fix $\alpha\in(0,1/2)$ and let $A$ be sufficiently large in terms of $\alpha$. Let $w=\alpha A/4$ and $B\le2A+w$. For each even integer $b\in[0,2w]$ there is an integer $q$ such that $q$ and $q+b$ both satisfy~\eqref{qcond}.
\end{lem}
\bp
Let $K$ be an integer greater than $2/\alpha$, and set $M=K!$. By the Chinese remainder theorem, we may choose $c$ so that $c$ and $c+b$ are both units modulo~$M$. Indeed, for each prime $p\le K$ we only need to dodge the residues $0$ and $-b$. For $p=2$ these coincide, since $b$ is even. Let $\mathcal Q$ consist of the integers $q\in(2A+w,2A+2w]$ congruent to $c$ modulo~$M$, and let~$N=w/M+O(1)$ be its size, so that $N\ge\alpha A/(5M)$ for large $A$. Each~$q\in\mathcal Q$ satisfies
\[B<q\le q+b\le2A+4w=(2+\alpha)A.\]

It remains to bound the proportions of nonunits. Both $\mathcal Q$ and $\mathcal Q+b$ are arithmetic progressions of $N$ positive integers less than $3A$ with common difference $M$, whose terms are coprime to $M$. By Lemma~\ref{avgtotient}, the average of~$\beta(q)+\beta(q+b)$ over $q\in\mathcal Q$ is at most $2/K$ for large $A$. Choose $q$ for which this sum is at most its average. In particular, both $\beta(q)$ and $\beta(q+b)$ are at most $2/K<\alpha$, so $q$ and $q+b$ both satisfy~\eqref{qcond}.
\ep

\subsection{Reflection \texorpdfstring{$\circ$}{o} reflection}

We now show that translation by a small even integer almost preserves the pattern of speeds and holes in $[2n]$. Because of our speed limit, we can afford to neglect the speeds above $2n$.

\begin{lem}\label{symmetry}
    For every $\delta>0$ there is $\alpha\in(0,1/2)$ with the following property for all sufficiently large $A$. If $B\le(2+\alpha/4)A$ and $V$ has no loose witness, then for every even integer $b\in[0,\alpha A/2]$,
    \begin{equation}\label{translation}
        \#\{a\in[2n-b]:\text{exactly one of $a,a+b$ is a speed}\}\le\delta A.
    \end{equation}
\end{lem}

\bp
Apply Lemma~\ref{reflection} with tolerance $\delta/2$ and take $\alpha<1/2$. Take $A$ large enough for both Lemmas~\ref{reflection} and~\ref{twomoduli} to apply, and let $w=\alpha A/4$, so that~$B\le 2A+w$.

Fix an even $b\in[0,\alpha A/2]=[0,2w]$. By Lemma~\ref{twomoduli}, we can choose $q$ so that $q$ and $q+b$ both satisfy~\eqref{qcond}. For $a\in[2n-b]$, consider the two reflections in Figure~\ref{fig:compose},
\[
 a\xrightarrow{R_q}q-a\xrightarrow{R_{q+b}}a+b.
\]
The integer $q-a$ may lie above $2n$, but it lies in $[q-1]$. Since both moduli exceed every speed, $q-a$ represents a speed modulo either modulus exactly when $q-a\in V$.

Suppose exactly one of $a,a+b$ is a speed. If $q-a$ is a speed, one of the two reflections pairs two speeds. Otherwise one of them pairs two integers outside $V$. Thus, either $a$ belongs to $X\cup Y$ modulo~$q$ or $a+b$ belongs to~$X\cup Y$ modulo~$q+b$.

Distinct $a$ give distinct residues $a$ modulo~$q$ and distinct residues $a+b$ modulo~$q+b$. By Lemma~\ref{reflection}, each case accounts for at most $\delta A/2$ choices of $a$, giving at most $\delta A$ in total.
\ep

\subsection{The even and odd strips}\label{sec:cells}

We want to show that $V$ looks like $[n]$ or $2[n]$. A natural attempt is to write the integers of $[2n]$ in increasing order in a strip of \textit{cells}, and color each speed black and each hole white. 
The picture of $[n]$ looks like a progress bar, filled from the left. To describe this picture, we call a strip sorted if no hole comes before a speed. Quantitatively, we call a position immediately before or after a cell a \textit{cut}. Since the cells are contiguous, $[2n]$ has exactly $2n+1$ cuts. Given a cut, we call a cell \textit{misplaced} if it is a hole before the cut or a speed after it, that is, if it lies on the wrong side of the cut. Thus, a strip is sorted if and only if some cut leaves no cell misplaced. 

\begin{figure}[ht]
\centering
\begin{tikzpicture}[x=0.55cm,y=0.55cm]
  \foreach \y/\name/\step/\last in {1.9/{[7]}/1/7, 0/{2[7]}/2/14}{
    \node[anchor=east,font=\small] at (-0.2,\y+0.5) {$\name$};
    \foreach \j in {1,...,14}{
      \draw (\j-1,\y) rectangle (\j,\y+1);
      \node[font=\scriptsize] at (\j-0.5,\y-0.3) {\j};
    }
    \foreach \j in {\step,...,\last}{
      \pgfmathtruncatemacro{\ok}{mod(\j,\step)==0}
      \ifnum\ok=1 \fill[black!80] (\j-1,\y) rectangle (\j,\y+1); \fi
    }
  }
  \draw[very thick,dashed,red!75!black] (7,1.6) -- (7,3.25) node[above,font=\scriptsize] {cut};
  \node[anchor=west,font=\scriptsize] at (14.2,0.5) {no good cut};
\end{tikzpicture}
\caption{The integers $1,\dots,14$ in a single strip for $n=7$, with speeds in black. The strip of $[7]$ is sorted, with its cut between $7$ and $8$. In $2[7]$ the colors alternate, so every cut leaves many cells misplaced.}\label{fig:one-row}
\end{figure}
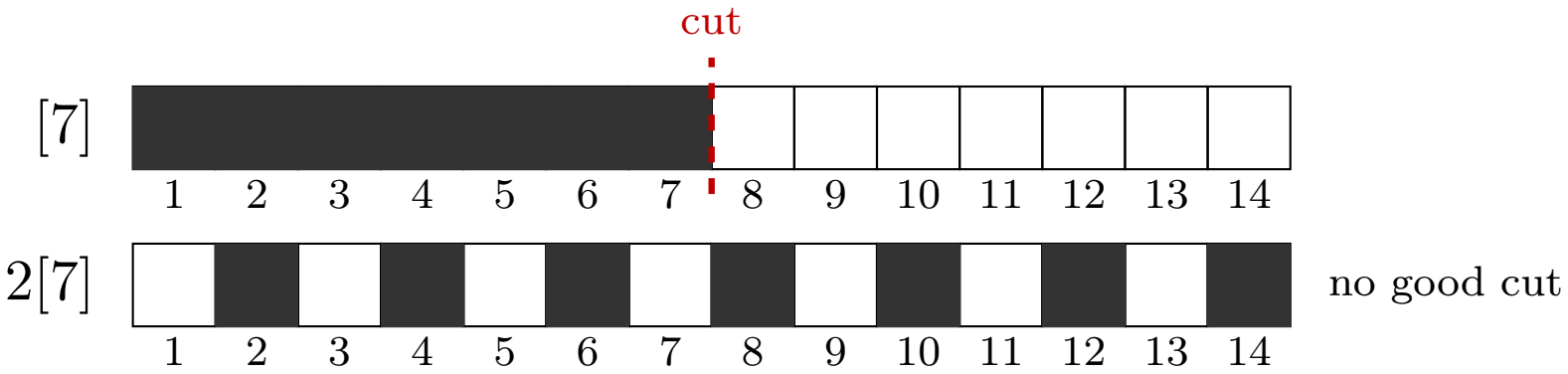

The strip of $[n]$ is sorted, witnessed by the cut between $n$ and $n+1$. A ``nearly sorted'' strip, for which some cut leaves only a few cells misplaced, is exactly the kind of structure we are after. However, the attempt to cut~$2[n]$ in one go would fail miserably. Its speeds and holes alternate at every integer, so every cut leaves at least $n$ cells misplaced; see Figure~\ref{fig:one-row}.

\begin{figure}[ht]
\centering
\begin{tikzpicture}[x=0.64cm,y=0.55cm]
  \foreach \dx/\name/\evenblack/\oddblack in {0/{V=[7]}/3/4, 9.2/{V=2[7]}/7/0}{
    \begin{scope}[xshift=\dx*0.64cm]
    \node[font=\small] at (3.5,4.9) {$\name$};
    \node[anchor=east,font=\scriptsize] at (-0.15,3.5) {even};
    \node[anchor=east,font=\scriptsize] at (-0.15,1.7) {odd};
    \foreach \i in {1,...,7}{
      \ifnum\i>\evenblack \def\ec{white}\else \def\ec{black!80}\fi
      \ifnum\i>\oddblack \def\oc{white}\else \def\oc{black!80}\fi
      \filldraw[fill=\ec] (\i-1,3) rectangle (\i,4);
      \filldraw[fill=\oc] (\i-1,1.2) rectangle (\i,2.2);
      \pgfmathtruncatemacro{\ev}{2*\i}
      \pgfmathtruncatemacro{\od}{2*\i-1}
      \node[font=\scriptsize] at (\i-0.5,2.65) {\ev};
      \node[font=\scriptsize] at (\i-0.5,0.85) {\od};
    }
    \draw[very thick,dashed,red!75!black] (\evenblack,2.7) -- (\evenblack,4.3);
    \draw[very thick,dashed,red!75!black] (\oddblack,0.9) -- (\oddblack,2.5);
    \end{scope}
  }
\end{tikzpicture}
\caption{The even and odd strips of $[7]$ and $2[7]$. All four strips are sorted: the red dashed cuts leave no cell misplaced.
}\label{fig:cells}
\end{figure}
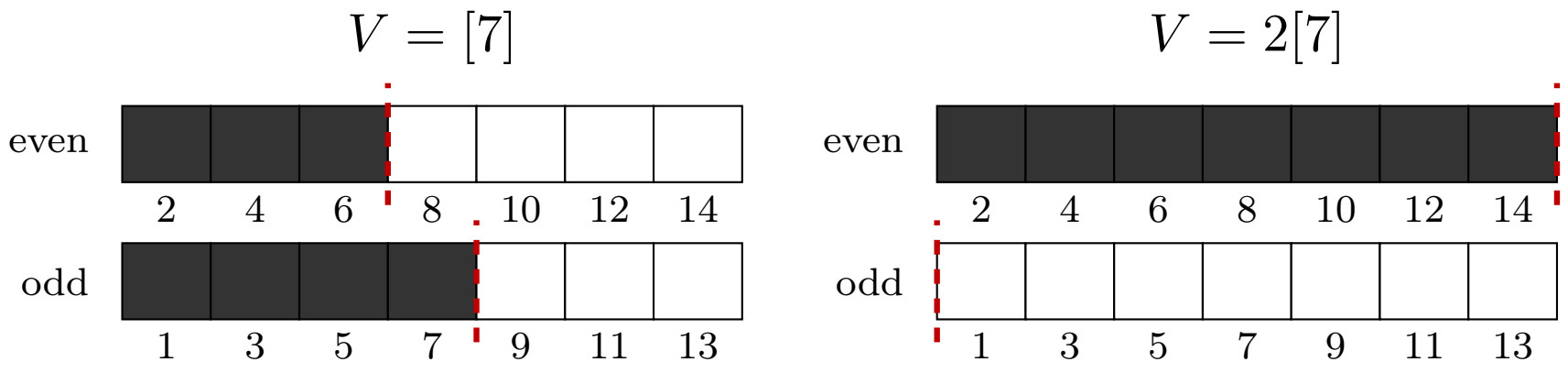

Giving the even and the odd integers their own strips fixes this. Each strip has $n$ cells. For $i\in[n]$, the $i$th cell of the \textit{even strip} denotes $2i$, and the~$i$th cell of the \textit{odd strip} denotes $2i-1$.
In this drawing, both strips of~$[n]$ and both strips of $2[n]$ are sorted. For $2[n]$, the even strip is cut after its last cell, and the odd strip is cut before its first cell. Figure~\ref{fig:cells} shows both examples for $n=7$.

Our next goal is to show that each strip is nearly sorted, that is, some cut leaves only a few cells misplaced.

\subsection{A shift that carries holes to holes}\label{sec:good-shift}

Lemma~\ref{symmetry} alone cannot show that the strips are nearly sorted. Inequality~\eqref{translation} says that every short even shift changes few colors. A sorted strip has this property, but so does a strip that reads WB or BWBW with long runs, where W stands for a run of holes and B for a run of speeds. 

What sets a sorted strip apart is direction. The plan is to count only the hole-to-speed changes under a fixed small positive even shift $z$. In a sorted strip, the count is zero. In contrast, if a run of at least $z/2$ holes is directly followed by a run of at least $z/2$ speeds, then each of the last $z/2$ holes of the first run contributes to the count.

We therefore look for one such shift $z$ for which, apart from the ends of the strips, at most $z/4<z/2$ holes $H$ have a speed at $H+z$.
We will argue that such a shift, together with Lemma~\ref{symmetry}, establishes nearly sorted strips as the only possible picture.
Inequality~\eqref{translation} does not give this shift, since its error is of order $\delta A$ and not a fraction of $z$. This time, we will use Lemma~\ref{twoholes} with~$L=1$ to find just one hole $d$ below $2A$. Reflecting first about $d/2$ and then about $q/2$ gives the desired shift $z=q-d$. 

\begin{lem}\label{goodshift}
    For every $\sigma\in(0,1/10]$ there is $\epsilon_\sigma>0$ with the following property for all sufficiently large $A$. If $V$ has no loose witness and~$B\le(2+\epsilon_\sigma)A$, there is a positive even integer $z\le \sigma A$ for which at most $z/4$ of the holes~$H\in(z,2n-2z]$ have $H+z\in V$.
\end{lem}
\bp
Apply Lemma~\ref{twoholes} with this $\sigma$ and $L=1$, and Lemma~\ref{reflection} with tolerance $\sigma/64$. Choose $\alpha>0$ small enough for both lemmas. 
Take $\epsilon_\sigma=\alpha/4$. For sufficiently large $A$, Lemma~\ref{twomoduli} with $b=0$ gives a modulus $q$ satisfying~\eqref{qcond}.

Let $x$ and $d=d_1$ be supplied by Lemma~\ref{twoholes}, and set $z=q-d$. Then~$z\in\{x,2x,4x\}$ is even and
\[
   \frac{\sigma A}8<x\le z\le4x\le\sigma A.
\]
By Lemma~\ref{twoholes}, fewer than $x/8\le z/8$ residues modulo~$d$ are nonunits. Our choice of tolerance gives a similar allowance for the reflection about $q/2$. By Lemma~\ref{reflection}, at most $\sigma A/64<z/8$ residues have the same color as their reflected partners.

Take a hole $H$ with $z<H\le 2n-2z$ and let $T=d-H$. Since $d=q-z$ exceeds $2n-z$, we have $T>z$. Also $T<d<2A\le B$, so $T$ is either a speed or a hole. Suppose $H$ is coprime to $d$, and hence to $T=d-H$. If~$T$ were a hole, then $(H,T)$ would be a hole-sum pair with $H+T=d<2A$. 
Lemma~\ref{rules} would give $d+\min\{H,T\}\le B$. But $H$ and $T$ both exceed $z$, so
\[
  d+\min\{H,T\}>d+z=q>B.
\]
Thus, $T$ is a speed. Reflecting $T$ about $q/2$ takes it to $q-T=H+z$, which is a hole unless this reflection fails to exchange the colors.

It remains to count the exceptions. The starting places $H$ lie in $[d-1]$, so fewer than $z/8$ of them are nonunits modulo~$d$. Distinct $H$ give distinct~$T$, so fewer than $z/8$ more can fail at the second reflection. Together these account for at most $z/4$ holes $H$.
\ep

\section{Putting the two strips in order}\label{sec:classify}

\subsection{Sorting the strips}

\begin{figure}[ht]
\centering
\begin{tikzpicture}[x=0.335cm,y=0.48cm,>={Stealth[length=1.8mm]}]
  \foreach \i/\speeds/\total in {0/{1,2,3,4,5,6,7,8}/8,1/{1,3,6}/3,2/{1,2,3,4,5,6,8}/7,3/{1,4}/2}{
    \begin{scope}[shift={(8.8*\i,0)}]
      \foreach \j in \speeds
        \fill[black!80] (\j-1,0) rectangle (\j,1);
      \foreach \j in {1,...,7} \draw[black!40] (\j,0) -- (\j,1);
      \draw (0,0) rectangle (8,1);
      \foreach \j in {1,...,8}{
        \pgfmathtruncatemacro{\num}{17+16*\i+2*\j-2}
        \node[font=\tiny] at (\j-0.5,-0.33) {\num};
      }
      \draw[decorate,decoration={brace,mirror,amplitude=3.5pt}] (0,-0.66) -- (8,-0.66)
        node[midway,below=4pt,font=\scriptsize] {$\total$ speeds};
    \end{scope}
  }
  \node at (-1.3,0.5) {$\cdots$};
  \node at (35.7,0.5) {$\cdots$};
  \draw[->,thick,blue!70!black] (12.3,1.1)
    .. controls (13.2,2.05) and (20.2,2.05) ..
    node[midway,above,font=\small] {$+z$} (21.1,1.1);
  \draw[very thick,dashed,red!75!black] (26,-0.5) -- (26,1.65)
    node[above,font=\scriptsize] {cut};
\end{tikzpicture}
\caption{Four blocks of the odd strip. Here $z=16$, and the first and third blocks are heavy. The arrow is a hole-to-speed shift by $+z$. 
}\label{fig:sortcut}
\end{figure}
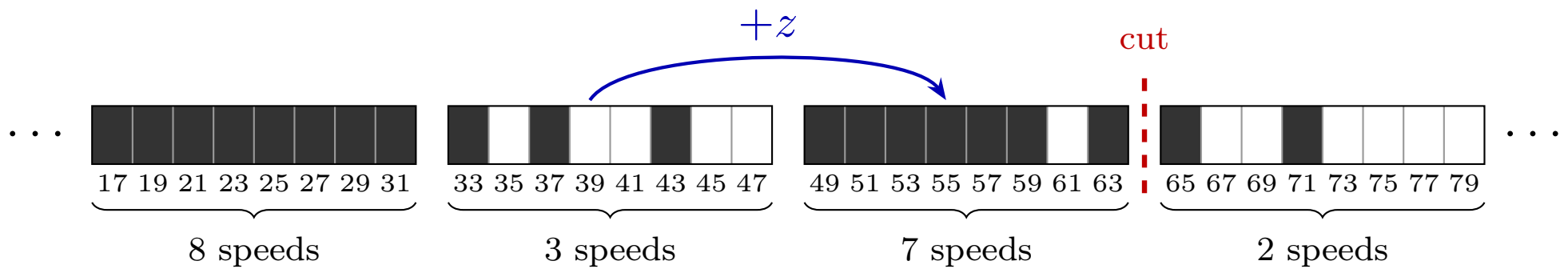

\begin{samepage}
Let $z$ be the shift from Lemma~\ref{goodshift}. We will group the cells in each strip into blocks of $z/2$ consecutive cells, so that adding $z$ takes a cell to the same position in the next block. Call a block \textit{heavy} if more than three quarters of its cells are speeds. Our plan is to cut each strip just after its last heavy block, as in Figure~\ref{fig:sortcut}. Every block after the cut is then fairly empty, since none is heavy. Lemma~\ref{goodshift} will show that every block before the cut is fairly full, and Lemma~\ref{symmetry} limits how many cells of a block disagree with the rest.\par
\end{samepage}

\begin{lem}\label{terminal}
    For every $\tau>0$ there is $\epsilon>0$ with the following property for all sufficiently large $A$. Suppose $V$ has no loose witness and $B\le(2+\epsilon)A$. Each strip has a cut that leaves at most $\tau A$ cells misplaced.
\end{lem}
\bp
We may assume $\tau\le1/4$. We need the shift from Lemma~\ref{goodshift} to lie within the range of~\eqref{translation}, so we choose the translation range first. Let $\delta=\tau/6$, choose $\alpha$ from Lemma~\ref{symmetry} with tolerance $\delta$, and take $\sigma=\min\{\delta,\alpha/2\}$. Choose $\epsilon$ small enough and $A$ large enough for Lemmas~\ref{symmetry} and~\ref{goodshift} to apply. We obtain a positive even shift $z\le \sigma A$ for which at most $z/4$ holes $H$ with~$z<H\le 2n-2z$ have a speed at $H+z$.

Fix either strip and let $\ell=z/2$. Trim $\ell$ cells from each end of the strip, so the remaining cells lie in $(z,2n-z]$. Partition them from left to right into blocks of $\ell$ cells, trimming off any incomplete block at the end. We have trimmed fewer than $3\ell$ cells in total.

Cut the strip just after its last heavy block, or before its first block if there is none. Every block after the cut contains at least $\ell/4$ holes, since none is heavy. We claim that every block before the cut contains at least~$\ell/4$ speeds. In other words, every block contains at least $\ell/4$ correctly placed cells.

To see this, compare two consecutive blocks by matching each cell $H$ in the first with $H+z$ in the second; see Figure~\ref{fig:sortcut}. Since both cells lie in~$(z,2n-z]$, we have $H\in(z, 2n-2z]$. Each time a hole is matched with a speed we gain one speed, and each time a speed is matched with a hole we lose one. By Lemma~\ref{goodshift}, there are at most $z/4=\ell/2$ total gains. Thus, any later block in the same strip has at most $\ell/2$ more speeds than an earlier one. In particular, since the last heavy block has at least $3\ell/4$ speeds, no block before that can have fewer than $\ell/4$ speeds.

Let $m$ be the number of misplaced cells in the complete blocks of the strip. Each misplaced cell can be paired with at least $\ell/4$ correctly placed cells in its block, all in its opposite color. This gives at least $m\ell/4$ color disagreements within blocks.

On the other hand, two cells in the same block differ by an even integer $b$ with $0<b<z\le\alpha A/2$. For each such $b$, Lemma~\ref{symmetry} gives at most $\delta A$ pairs of different colors. Summing over the $\ell-1$ possible differences gives
\[
  \frac{m\ell}{4}\le (\ell-1)\delta A\quad\Rightarrow\quad m\le 4\delta A.
\]
Including the trimmed cells, the total number of misplaced cells in the strip is at most
\[
 4\delta A+3\ell< 4\delta A+2z\le6\delta A\le\tau A.\qedhere
\]
\ep

\subsection{Identifying the model}

\begin{figure}[ht]
\centering
\begin{tikzpicture}[x=0.85cm,y=0.6cm,>={Stealth[length=1.8mm]}]
  \node[anchor=east,font=\scriptsize] at (-0.1,1.65) {even};
  \node[anchor=east,font=\scriptsize] at (-0.1,0.35) {odd};
  \foreach \dx/\title/\ecut/\ocut in {0/{both test integers are speeds}/3.35/3.1, 7.4/{a test integer is a hole}/5.85/0.35}{
    \begin{scope}[xshift=\dx*0.85cm]
      \node[font=\small] at (3,3.45) {\title};
      \fill[black!70] (0,1.3) rectangle (\ecut,2);
      \fill[black!70] (0,0) rectangle (\ocut,0.7);
      \fill[teal!55,opacity=0.4] (2.6,-0.25) rectangle (3,2.25);
      \draw (0,1.3) rectangle (6,2);
      \draw (0,0) rectangle (6,0.7);
      \draw[very thick,dashed,red!75!black] (\ecut,1.1) -- (\ecut,2.2);
      \draw[very thick,dashed,red!75!black] (\ocut,-0.2) -- (\ocut,0.9);
      \node[font=\scriptsize] at (2.8,-0.8) {window};
    \end{scope}
  }
  
  \draw (2.82,2) -- (2.8,2.35) node[above,font=\scriptsize,inner sep=1pt] {$y_0$};
  \node[font=\scriptsize] at (1.45,-0.45) {$y_1$};
  \draw (1.62,-0.36) -- (2.55,0.21);
  \draw[gray,line width=0.7pt,fill=black] (2.73,0.35) circle (2pt);
  \draw[gray,line width=0.7pt,fill=black] (2.83,1.65) circle (2pt);
  
  \begin{scope}[xshift=7.4*0.85cm]
    \draw[gray,line width=0.7pt,fill=white] (2.8,0.35) circle (2pt);
    \node[font=\scriptsize] at (3.18,0.35) {$y_i$};
    \draw[gray,line width=0.7pt,fill=black] (5.6,1.65) circle (2pt);
    \node[above,font=\scriptsize,inner sep=1pt] at (5.6,2.35) {$2y_i$};
    \draw (5.6,2) -- (5.6,2.35);
    \draw[->,thick] (2.85,0.55) .. controls (3.6,1.2) and (4.9,1.15) .. (5.5,1.55);
  \end{scope}
\end{tikzpicture}
\caption{The two cases in the proof of Proposition~\ref{structure}. If both test integers are speeds, the two cuts lie past them. If a test integer $y_i$ is a hole, the cut of the even strip lies past $2y_i$, almost at the end of the strip.}\label{fig:testing}
\end{figure}
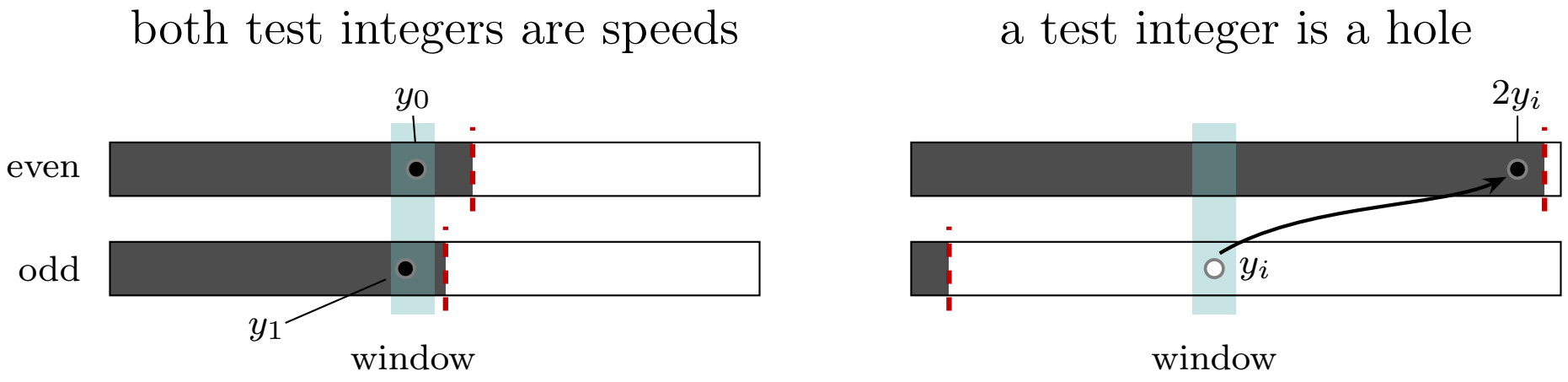

Once both strips are nearly sorted, it remains to locate their cuts. We apply the equality case of Lemma~\ref{rules} to one even and one odd integer just below~$A$.
Figure~\ref{fig:testing} shows the two cases.

\bp[Proof of Proposition~\ref{structure}]
We may assume $\delta\le1/4$. Let $\tau=\delta/8$. By Lemma~\ref{terminal}, we can choose $\epsilon\le1/10$ small enough and $A$ large enough that each strip has a cut that leaves at most $\tau A$ cells misplaced. Fix these cuts and let $m\le 2\tau A$ be the total number of misplaced cells in the two strips. 

As candidates for the test integers, we take the last $m+1$ integers of each parity in $[n]$: that is, the window $[n-2m-1,n]$.
Since $\tau\le1/32$ and~$\epsilon\le1/10$, for large $A$ each candidate $y$ satisfies
\[
   y\ge n-2m-1>0.7A\ge\frac B3.
\]
In particular $2y>n$, so the pairs $\{y,2y\}$ are disjoint. At most $m$ pairs contain a misplaced cell. Thus, for each parity at least one candidate survives. Fix a surviving even $y_0$ and a surviving odd $y_1$.

Suppose first that both test integers are speeds. Neither is misplaced, so the cut of each strip comes after the test integer. Hence every integer up to~$n-2m-1$ that is not misplaced is a speed. There are at most $m+(2m+1)$ holes in $[n]$. Set $W=[n]$.

Suppose instead that a test integer $y_i$ is a hole. Since $B/3<y_i<A$, the equality case of Lemma~\ref{rules} shows that $(y_i,y_i)$ is not hole-sum, so $2y_i$ is a speed. As $2y_i$ is not misplaced, the cut of the even strip comes after $2y_i$. Each hole in $2[n]$ is therefore misplaced or one of the $n-y_i$ even integers above $2y_i$. There are at most $m+(n-y_i)\le m+(2m+1)$ such holes. Set~$W=2[n]$.

In either case, $|W\-V|\le3m+1\le6\tau A+1\le\delta A$ for large $A$.
Since $V$ and $W$ both have $n$ elements,
$|V\-W|=|W\-V|$. \ep

\section{From approximate to exact structure}\label{sec:endgame}

In this section we prove Theorem~\ref{exact}. Let $\tau=10^{-5}$, and choose $\epsilon\in(0,1/20]$ small enough for Proposition~\ref{structure} with tolerance $\tau$. Fix a sufficiently large $n$ and let $V$ be any set of $n$ distinct positive integer speeds at most $(2+\epsilon)n$, so that $B\le(2+\epsilon)A$. Suppose $V$ has no loose witness. Then Proposition~\ref{structure} gives a model $W$, either $[n]$ or~$2[n]$, for which 
\[
 |W\-V|=|V\-W|\le \tau A.
\]
If $W=[n]$, we will show that $V$ has the form \eqref{doubled}. If $W=2[n]$, we will show that $V=2[n]$.
In both cases, we will construct a loose witness should the desired conclusion fail.

\subsection{Choosing a hole}\label{sec:choosing-hole}

Both constructions start with a small nonempty set $S$ of holes. We want to choose one of them, $h$, and then try many integers $u$ from a long interval. Each such~$u$ gives a potential loose witness, which works unless one of a few particular integers is a speed. Each such speed rules out only a few choices of~$u$, so we want an~$h$ that has more choices than these speeds can rule out. The next lemma shows that some $h\in S$ has this property, whatever the interval.

\begin{lem}\label{goodhole}
    Suppose $A$ is sufficiently large, and let $S\subseteq[2A]$ have $s$ elements, where $1\le s\le 10^{-5}A$. Some $h\in S$ has the following property.
    Every set of at least $A/8$ consecutive integers contains more than $3s$
    integers coprime to $2h$.
\end{lem}
\bp
We first choose $h$ for which $1-\beta(2h)$ is large, and then count the integers coprime to $2h$ in an arbitrary set of consecutive integers.

By the Chinese remainder theorem,
\[
  1-\beta(2h)=\prod_{p\mid 2h}\left(1-\frac1p\right).
\]
Let $K=\ceil*{3A/s}$. For each prime $p>K$, at most $2A/p$ elements of $S$ are multiples of $p$. Averaging over $h\in S$ and using~\eqref{primesum}, we obtain
\[
 \frac1s\sum_{h\in S}\ \sum_{\substack{p\mid h\\p>K}}\frac1p
 \le\frac{2A}s\sum_{p>K}\frac1{p^2}\le\frac A{sK}\le\frac13.
\]
Choose $h$ for which the inner sum is at most $1/3$. By the union bound, \[\prod_{\substack{p\mid h\\p>K}}\left(1-\frac1p\right)\ge 1-\sum_{\substack{p\mid h\\p>K}}\frac1p\ge \frac23.\] 

For the small odd primes we can afford to include every odd integer from~$3$ to $K$. Indeed, 
\[
 \prod_{\substack{3\le m\le K\\m\ \text{odd}}}\left(1-\frac1m\right)
 \ge\prod_{\substack{3\le m\le K\\m\ \text{odd}}}\sqrt{\frac{m-2}m}
 \ge\frac1{\sqrt{K}},
\]
where we used the AM--GM inequality $(1+(m-2)/m)/2\ge\sqrt{(m-2)/m}$. 

Including the factor $1/2$ for the prime $2$, we get
\[
 1-\beta(2h)\ge\frac12\cdot\frac1{\sqrt K}\cdot\frac23
 \ge\frac16\sqrt{\frac{s}{A}}.
\]

Next, let $I$ be a set of $N\ge A/8$ consecutive integers, and let $D$ be the product of the distinct primes dividing $2h$. An integer is coprime to~$2h$ exactly when it is coprime to $D$, and $\beta(D)=\beta(2h)$. We claim that at least~$(N/2)(1-\beta(D))$ integers in $I$ are coprime to $D$.

If $D\le N$, we can fit $\floor*{N/D}$ disjoint blocks of $D$ consecutive integers in $I$. Together they cover at least half the interval, and in each block a proportion~$1-\beta(D)$ of the integers are coprime to $D$.

Otherwise $N<D\le 2h\le 4A\le32N$. 
Since $N>128!$ for large~$A$, some prime $p$ dividing $D$ exceeds $128$. 
Let $d=D/p$ and note that~$N/d>128/32=4$. Each unit modulo~$d$ occurs at least $\floor*{N/d}$ times in~$I$. At most one of these occurrences is divisible by $p$, since two would differ by a nonzero multiple of $pd=D>N$. Here we used that $p$ and $d$ are coprime because $D$ is squarefree. Thus, each unit gives at least $\floor*{N/d}-1\ge N/(2d)$ integers coprime to $D$. Summing over the $d(1-\beta(d))$ units modulo~$d$ gives at least $(N/2)(1-\beta(d))\ge(N/2)(1-\beta(D))$ such integers, as claimed.

In either case, the number of integers in $I$ coprime to $2h$ is at least
\[
       \frac N2(1-\beta(2h))
       \ge\frac A{16}\cdot\frac16\sqrt{\frac sA}
       =\frac{\sqrt{As}}{96}>3s,
\]
since $A/s\ge10^5>288^2$.
\ep
We treat the case $W=[n]$ in Section~\ref{sec:near-n} and the case $W=2[n]$ in Section~\ref{sec:near-2n}.
The two models will call for different intervals $I$. 

\subsection{Speeds close to \texorpdfstring{$[n]$}{[n]}}\label{sec:near-n}
In this subsection $W=[n]$, so $|[n]\-V|\le\tau A$.
Let $S$ be the set of holes in~$(0,B/3]$, and let $s=|S|$. Since $B/3<A$ for large $A$, we have $s\le\tau A$. Each hole $r$ in $(B/3,n]$ forces $2r$ to be a speed by the equality case of Lemma~\ref{rules}. Call these the \textit{forced} speeds. They are distinct even speeds in $(2B/3,2n]$, above $n$. Since the number of speeds above $n$ equals the number of holes in~$[n]$, exactly $s$ speeds above $n$ are not forced. Call them \textit{stray} speeds.

If $s=0$, all holes in $[n]$ exceed $B/3\ge 2n/3$, and all speeds above $n$ are forced, so taking $R=[n]\-V$ gives exactly~\eqref{doubled} and we are done. Thus, we may assume $s\ge1$. 
Our candidate modulus will be~$q=2u+h$, where $h\le B/3$ is a hole and $u$ lies in
\[
 I=\left(\frac B2,\frac{3A-B/3}{2}\right)\cap\Z .
\]
The length of the open interval is $3A/2-2B/3\ge2A/15$, so $I$ contains at least $A/8$ integers for large $A$. Apply Lemma~\ref{goodhole} to the set $S$. It gives a hole~$h$ such that more than $3s$ integers $u\in I$ are coprime to $h$ and have~$u+h$ odd. To see this, apply the property of $h$ to the set $I+h$ of $|I|\ge A/8$ consecutive integers, and note that $u+h$ is coprime to $2h$ exactly when $u$ is coprime to~$h$ and $u+h$ is odd.

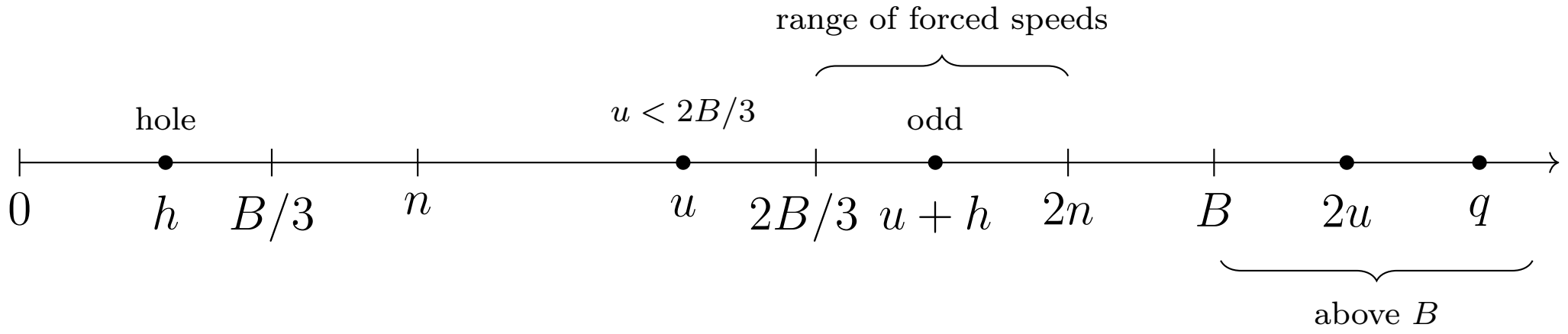
\begin{figure}[!htb]
\centering
\begin{tikzpicture}[x=1.15cm,y=1cm]
  \draw[->] (0,0)--(11.6,0);
  \foreach \x/\l in {0/0, 1.9/{B/3}, 3.0/n, 6.0/{2B/3}, 7.9/2n, 9.0/B}{
    \draw (\x,0.12)--(\x,-0.12);
    \ifdim\x pt=6pt
      \node[below,xshift=-3pt] at (\x,-0.12) {$\l$};
    \else
      \node[below] at (\x,-0.12) {$\l$};
    \fi
  }
  \foreach \x/\l/\c in {1.1/h/hole, 5/u/{$u<2B/3$}, 6.9/{u+h}/odd, 10.0/{2u}/{}, 11.0/q/{}}{
    \fill (\x,0) circle (1.8pt);
    \node[below=4pt] at (\x,0) {$\l$};
    \node[above=4pt,font=\scriptsize] at (\x,0) {\c};
  }
  \draw[decorate,decoration={brace,amplitude=5pt}] (6.0,0.75)--(7.9,0.75) node[midway,above=6pt,font=\scriptsize] {range of forced speeds};
  \draw[decorate,decoration={brace,amplitude=5pt,mirror}] (9.05,-0.85)--(11.4,-0.85) node[midway,below=6pt,font=\scriptsize] {above $B$};
\end{tikzpicture}
\caption{A typical size comparison. Either $u$ and $u+h$ are both holes, which is a problem, or one of them is a stray speed, of which there are only a few.}\label{fig:consecutive}
\end{figure}

For each such choice, take $q=2u+h<3A$, which is coprime to $u$ because $h$ is. Since $2u>B$, the only possible speeds congruent to $0,\pm u,\pm2u$ modulo~$q$ are
\[h,\qquad u,\qquad u+h.\]
We already chose $h$ to be a hole. By Fact~\ref{modular} with~$k=3$, $u$ or $u+h$ must be a speed, or else $t_q(u)$ would be a loose witness. Both $u$ and $u+h$ exceed~$n$, but neither can be forced: $B\ge2A$ gives $u<(3A-B/3)/2\le2B/3$, and~$u+h$ is odd. Thus, either would have to be stray, as Figure~\ref{fig:consecutive} illustrates.

A stray speed $v$ rules out at most two choices of $u$, namely $u=v$ and~$u=v-h$. Since there are more than $3s$ choices but only $s$ stray speeds, some $u$ survives, and $t_q(u)$ is a loose witness, contradicting our assumption on $V$.

\subsection{Speeds close to \texorpdfstring{$2[n]$}{2[n]}}\label{sec:near-2n}
In this subsection $W=2[n]$, so $|2[n]\-V|\le\tau A$. Let $S$ be this set. If $S$ is empty, then $V=2[n]$ and we are done, so assume otherwise. Let~$s=|S|$. Then $1\le s\le\tau A$ for large $A$, and the number of odd speeds is at most~$|V\-2[n]|=|2[n]\-V|\le s$.
Consider the interval
\[
   I=\left(\frac{3B}4,2A\right)\cap\Z .
\]
The interval length $2A-3B/4$ lies between $A/4$ and $B/4$, so $I$ contains
at least $A/8$ integers for large $A$. Lemma~\ref{goodhole} gives an even hole $h\in S$
such that more than $3s$ integers $u\in I$ are coprime to $2h$; that is,
odd and coprime to~$h$.

If $h>B/2$, we use $h$ as the modulus. We consider the speeds congruent to $0$ or $\pm u$ modulo $h$. No speed is a multiple of $h$, because the only multiple of $h$
in $[B]$ is $h$, which is a hole. Both classes $\pm u$ modulo~$h$ are odd.
An odd speed $v$ rules out only the choices $u\equiv\pm v\pmod h$.
Each of these two classes occurs at most once in $I$, since the interval length is at most $B/4<h$. Thus, each odd speed rules out at most two choices of $u$.

If $h\le B/2$, we use $u$ as the modulus. Since $u>3B/4$, we have $u>h$ and $2u-h>B$. Every integer in $[B]$ congruent to $0,\pm h$ modulo~$u$ is among
\[
    h,\qquad u-h,\qquad u,\qquad u+h .
\]
The first is a hole, and the other three are odd. An odd speed $v$ rules out at most three choices of $u$, namely $u=v+h$, $u=v$ and $u=v-h$.

Since $h\le 2n$ and $u\in I$, the modulus is less than $2A$ in either case. The odd speeds, of which there are at most $s$, rule out at most $3s$ choices. Choose a
remaining $u$. By Fact~\ref{modular} with $k=2$,
$t_h(u)$ in the first case, or $t_u(h)$ in the second, is a loose witness.
This contradicts our assumption on $V$ and
completes the proof of Theorem~\ref{exact}.

\section{Small tight instances}\label{loggap}
\subsection{Proof of Theorem~\ref{gap}}
Fix a sufficiently large $n$ and a tight instance $V\neq[n]$ attaining $M_n$. We are done if $M_n\ge 2n$, so assume $\max V<2n$. Since $V$ is tight and hence has no loose witness, Theorem~\ref{exact} shows that $V$ must have the form~\eqref{doubled} with a nonempty $R$. Let $r=\max(R)$ and $d=n-r$, and note that $M_n=2r$.

We claim that every prime $p\in(d,2d]$ divides $r$. Indeed, $r+p\in(n,2n-r]$ and $2r+p\in(M_n,2A)$, and~\eqref{doubled} does not allow speeds in either range. Thus,~$(r,r+p)$ is hole-sum. If $p\nmid r$, Lemma~\ref{rules} would imply~$3r+p\le B$, but 
\[3r+p> 2r+n>\frac{7n}3>B.\]

Thus, every $p\in(d,2d]$ divides $r$. By the prime number theorem, \[\log n\ge \log r\ge \sum_{d< p\le2d}\log p=(1+o(1))d.\]

Hence $2n-M_n=2d\le(2+o(1))\log n$. This proves Theorem~\ref{gap}.

\subsection{The holes remain open}

Suppose $n$ is sufficiently large and $V\subseteq[2n]$ is a tight instance. Let~$S=[2n]\-V$ be the set of $n$ holes in~$[2n]$. Observe that $a+b\notin S$ whenever~$a,b\in S$ are coprime or equal. Indeed, this is clear if $V=2[n]$; otherwise, as shown in Section~\ref{sec:near-n}, every hole exceeds $B/3$, so the claim follows from Lemma~\ref{rules}.

This leaves us with one last question: can a larger subset of $[2n]$ also have this property? Our guess is no; that is, such a set has at most $n$ elements, just like an ordinary sum-free subset of $[2n]$.

\begin{conj}\label{copeq}
    Let $S\subseteq[2n]$. If $a+b\notin S$ whenever $a,b\in S$ are coprime or equal, then $|S|\le n$.
\end{conj}

Curiously, dropping either restriction allows us to take $(4/3+o(1))n$ integers. To avoid sums of coprime pairs, take the integers divisible by~$2$ or~$3$. To avoid doubles, take the integers whose prime factorization contains an even number of $2$'s.

\section*{Acknowledgments}

The author thanks Hao Huang for collaborating on Conjecture~\ref{copeq}, Ernie Croot for discussions about the coprime mappings approach of~\cite{BP} and how one might push past it, and Yifan Jing for a seminar talk on~\cite{HJ26}, which prompted the author to return to this problem.

\section*{Use of AI tools}

An initial proof of Theorem~\ref{main} was proposed by ChatGPT (6.2 Astra, OpenAI) in response to the author's request to strengthen the spillover argument of~\cite{jing2023measuregrowthcompactsemisimple}. In a series of subsequent discussions with ChatGPT, the author explored alternative approaches and substantially simplified the proof. For instance, the original compactness argument in $L^1$ was eventually replaced by elementary counting. The author reorganized and rewrote the proofs, with considerable assistance on the exposition and figures from Claude (Opus 5.5, Anthropic) and ChatGPT. The author has verified the entire argument and takes full responsibility for the content of this paper.

\bibliographystyle{abbrv}
\begingroup
\small\raggedright
\bibliography{bib}
\endgroup
\end{document}